\documentclass[12pt]{amsart}
\usepackage{amsmath,amssymb,amsthm}
\usepackage[margin=25mm,bottom=30mm,top=30mm]{geometry}
\usepackage{tikz}
\usepackage{hyperref}

\makeatletter
\def\subsection{\@startsection{subsection}{2}%
  \z@{.5\linespacing\@plus.7\linespacing}{.5\linespacing}%
  {\normalfont\bfseries}}
\makeatother

\theoremstyle{plain}
\newtheorem{theorem}{Theorem}[section]
\newtheorem{corollary}[theorem]{Corollary}

\newtheorem{lemma}[theorem]{Lemma}

\makeatletter
\newtheorem*{rep@theorem}{\rep@title}
\newenvironment{reptheorem}[1]{%
  \def\rep@title{Theorem~\ref{#1}}%
  \rep@theorem%
}{\endrep@theorem}
\newenvironment{repcorollary}[1]{%
  \def\rep@title{Corollary~\ref{#1}}%
  \rep@theorem%
}{\endrep@theorem}
\makeatother

\theoremstyle{definition}

\theoremstyle{remark}
\newtheorem{remark}[theorem]{Remark}

\numberwithin{equation}{section}

\newcommand{\CC}{\mathbb{C}}
\newcommand{\ZZ}{\mathbb{Z}}

\title[Uniform boundedness of roots of the $Q$-polynomial]{Uniform boundedness of roots of the $Q$-polynomial\\for alternating arborescent diagrams}
\author{Kotaro Shoji}
\address{Department of Mathematics, Graduate School of Science, Osaka Metropolitan University, 3-3-138, Sugimoto, Sumiyoshi-ku, Osaka, 558-8585, Japan}
\email{sj26992g@st.omu.ac.jp}
\date{}

\begin{document}

\begin{abstract}
We prove that if a link $L$ admits an alternating arborescent diagram, then all roots of its Brandt--Lickorish--Millett--Ho $Q$-polynomial $Q_L(x)$ satisfy $|x| < 14$. In particular, the roots of $Q_L(x)$ are uniformly bounded for all alternating Montesinos links, in contrast to the Alexander and Jones polynomials. We also show that neither hypothesis can be dropped by constructing families of non-alternating pretzel links and alternating weaving links whose $Q$-polynomials have unbounded roots.
\end{abstract}

\maketitle

\section{Introduction}

Let $Q_L(x) \in \mathbb{Z}[x, x^{-1}]$ denote the Brandt--Lickorish--Millett--Ho $Q$-polynomial~\cite{MR837528,Ho1985} of an unoriented link $L$, normalized by $Q_U(x) = 1$ for the unknot $U$ and determined by the skein relation
\[
  Q_{L_+}(x) + Q_{L_-}(x) = x\bigl(Q_{L_0}(x) + Q_{L_\infty}(x)\bigr).
\]
Like the Alexander and Jones polynomials, $Q_L(x)$ is a one-variable skein polynomial invariant (and a specialization of the two-variable Kauffman polynomial), with the distinguishing feature that it is an invariant of unoriented links.

A basic problem in knot theory is to determine whether a link belongs to a given class, such as $2$-bridge, alternating, or arborescent links. One approach is to study the roots of polynomial invariants. For example, the roots of the Alexander polynomials of $2$-bridge knots are uniformly bounded, as follows from the arguments in~\cite{LyubichMurasugi2012,KoseleffPecker2015}. However, uniform boundedness fails for both the Alexander and Jones polynomials among alternating Montesinos links. There are alternating Montesinos knots whose Alexander polynomials have arbitrarily large real roots~\cite[Theorem~15.2]{HirasawaMurasugi2013}, and the roots of the Jones polynomials of alternating pretzel links are dense in $\CC$~\cite{JinZhangDongTay2010}.

In this paper, we show that the $Q$-polynomial behaves differently on alternating arborescent diagrams, providing a simple obstruction via root boundedness. Here, an \emph{arborescent diagram} means a link diagram obtained as the closure of a $2$-tangle built recursively from single crossings by horizontal sums and vertical products.

\begin{theorem}[Uniform Boundedness]\label{thm:uniform-boundedness}
If a link $L$ admits an alternating arborescent diagram, then all roots of $Q_L(x)$ satisfy $|x| < 14$.
\end{theorem}

In contrast to the Alexander and Jones polynomials, Theorem~\ref{thm:uniform-boundedness} yields the following corollary.

\begin{corollary}[Alternating Montesinos Links]\label{cor:alt-montesinos}
If $L$ is an alternating Montesinos link, then all roots of $Q_L(x)$ satisfy $|x| < 14$.
\end{corollary}

Neither the alternating hypothesis nor the arborescent hypothesis in Theorem~\ref{thm:uniform-boundedness} can be omitted. Dropping the alternating condition allows unbounded roots among arborescent links, and dropping the arborescent condition allows unbounded roots among alternating links.

\begin{theorem}[Unbounded Roots for Non-Alternating Arborescent Links]\label{thm:pretzel-unbounded}
For the non-alternating pretzel links $L_n := P(4, -3, \dots, 4, -3)$ ($n$ pairs, $n \ge 2$), the $Q$-polynomial $Q_{L_n}(x)$ has roots $x_n$ satisfying
\[
  x_n = \sqrt{\frac{n}{\pi}}\, e^{\pm i\pi/4} + o(\sqrt{n}) \qquad (n \to \infty).
\]
In particular, the roots of $Q_{L_n}(x)$ are unbounded.
\end{theorem}

\begin{theorem}[Unbounded Roots for Alternating, Non-Arborescent Links]\label{thm:weaving-unbounded}
For the alternating weaving links $W(3, n) := \widehat{(\sigma_1 \sigma_2^{-1})^n}$ ($n \ge 4$), the $Q$-polynomial $Q_{W(3, n)}(x)$ has roots $x_n$ satisfying
\[
  x_n = -\frac{i}{\pi}\, n + o(n) \qquad (n \to \infty).
\]
In particular, the roots of $Q_{W(3, n)}(x)$ are unbounded.
\end{theorem}

Finally, we note that not every alternating arborescent link admits an alternating arborescent diagram. For example, the Borromean rings are such a link~\cite[p.~323]{Thistlethwaite1991}. Thus Theorem~\ref{thm:uniform-boundedness} does not cover all alternating arborescent links, and it remains open whether the roots of $Q_L(x)$ are uniformly bounded for all alternating arborescent links.

\section{Proofs of the Theorems}

For each integer $k \ge 2$, a \emph{$(k, k)$-tangle diagram} is an unoriented link diagram in the rectangle $[0, 1] \times [0, 1]$ meeting the boundary transversely at $k$ fixed points on $[0, 1] \times \{1\}$ and $k$ fixed points on $[0, 1] \times \{0\}$. Given two $(k, k)$-tangle diagrams $T_1, T_2$, their \emph{vertical stacking} $T_1 T_2$ is obtained by placing $T_1$ above $T_2$, identifying the bottom $k$ endpoints of $T_1$ with the top $k$ endpoints of $T_2$, and rescaling vertically into $[0, 1] \times [0, 1]$.

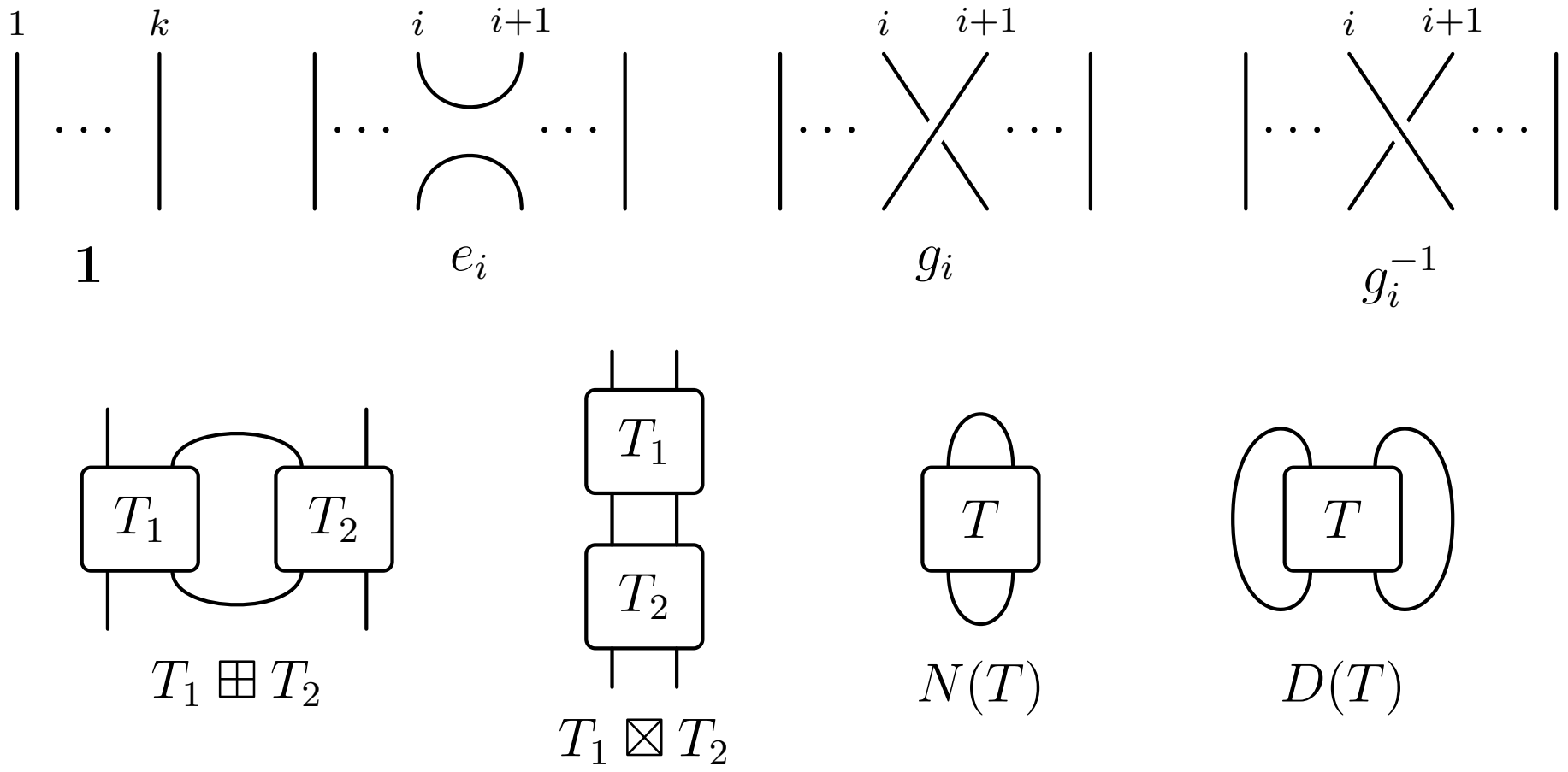
\begin{figure}[ht]
\centering
\begin{tikzpicture}[
  line cap=round,
  strand/.style={thick},
  tbox/.style={draw, thick, rounded corners=2pt, minimum width=0.9cm, minimum height=0.8cm, fill=white}
]
  \begin{scope}[xshift=0cm]
    \draw[strand] (0,0) -- (0,1.2);
    \node at (0.55,0.6) {$\cdots$};
    \draw[strand] (1.1,0) -- (1.1,1.2);
    \node[above] at (0,1.2) {$\scriptstyle 1$};
    \node[above] at (1.1,1.2) {$\scriptstyle k$};
    \node[below] at (0.55,-0.15) {$\mathbf{1}$};
  \end{scope}

  \begin{scope}[xshift=2.3cm]
    \draw[strand] (0,0) -- (0,1.2);
    \node at (0.4,0.6) {$\cdots$};
    \draw[strand] (0.8,1.2) .. controls (0.8,0.65) and (1.6,0.65) .. (1.6,1.2);
    \draw[strand] (0.8,0) .. controls (0.8,0.55) and (1.6,0.55) .. (1.6,0);
    \node at (2.0,0.6) {$\cdots$};
    \draw[strand] (2.4,0) -- (2.4,1.2);
    \node[above] at (0.8,1.2) {$\scriptstyle i$};
    \node[above] at (1.6,1.2) {$\scriptstyle i+1$};
    \node[below] at (1.2,-0.15) {$e_i$};
  \end{scope}

  \begin{scope}[xshift=5.9cm]
    \draw[strand] (0,0) -- (0,1.2);
    \node at (0.4,0.6) {$\cdots$};
    \draw[strand] (0.8,1.2) -- (1.6,0);
    \draw[white, line width=5pt] (0.8,0) -- (1.6,1.2);
    \draw[strand] (0.8,0) -- (1.6,1.2);
    \node at (2.0,0.6) {$\cdots$};
    \draw[strand] (2.4,0) -- (2.4,1.2);
    \node[above] at (0.8,1.2) {$\scriptstyle i$};
    \node[above] at (1.6,1.2) {$\scriptstyle i+1$};
    \node[below] at (1.2,-0.15) {$g_i$};
  \end{scope}

  \begin{scope}[xshift=9.5cm]
    \draw[strand] (0,0) -- (0,1.2);
    \node at (0.4,0.6) {$\cdots$};
    \draw[strand] (0.8,0) -- (1.6,1.2);
    \draw[white, line width=5pt] (0.8,1.2) -- (1.6,0);
    \draw[strand] (0.8,1.2) -- (1.6,0);
    \node at (2.0,0.6) {$\cdots$};
    \draw[strand] (2.4,0) -- (2.4,1.2);
    \node[above] at (0.8,1.2) {$\scriptstyle i$};
    \node[above] at (1.6,1.2) {$\scriptstyle i+1$};
    \node[below] at (1.2,-0.15) {$g_i^{-1}$};
  \end{scope}

  \begin{scope}[xshift=0.5cm, yshift=-3.0cm]
    \node[tbox] (A) at (0.45,0.6) {$T_1$};
    \node[tbox] (B) at (1.95,0.6) {$T_2$};
    \draw[strand] (0.2,1.0) -- (0.2,1.45);
    \draw[strand] (0.2,0.2) -- (0.2,-0.25);
    \draw[strand] (2.2,1.0) -- (2.2,1.45);
    \draw[strand] (2.2,0.2) -- (2.2,-0.25);
    \draw[strand] (0.7,1.0) .. controls (0.7,1.35) and (1.7,1.35) .. (1.7,1.0);
    \draw[strand] (0.7,0.2) .. controls (0.7,-0.15) and (1.7,-0.15) .. (1.7,0.2);
    \node[below] at (1.2,-0.35) {$T_1 \boxplus T_2$};
  \end{scope}

  \begin{scope}[xshift=4.4cm, yshift=-3.3cm]
    \node[tbox] (A) at (0.45,1.5) {$T_1$};
    \node[tbox] (B) at (0.45,0.3) {$T_2$};
    \draw[strand] (0.2,1.9) -- (0.2,2.2);
    \draw[strand] (0.7,1.9) -- (0.7,2.2);
    \draw[strand] (0.2,1.1) -- (0.2,0.7);
    \draw[strand] (0.7,1.1) -- (0.7,0.7);
    \draw[strand] (0.2,-0.1) -- (0.2,-0.4);
    \draw[strand] (0.7,-0.1) -- (0.7,-0.4);
    \node[below] at (0.45,-0.5) {$T_1 \boxtimes T_2$};
  \end{scope}

  \begin{scope}[xshift=7.0cm, yshift=-3.0cm]
    \node[tbox] (T) at (0.45,0.6) {$T$};
    \draw[strand] (0.2,1.0) .. controls (0.2,1.55) and (0.7,1.55) .. (0.7,1.0);
    \draw[strand] (0.2,0.2) .. controls (0.2,-0.35) and (0.7,-0.35) .. (0.7,0.2);
    \node[below] at (0.45,-0.35) {$N(T)$};
  \end{scope}

  \begin{scope}[xshift=9.8cm, yshift=-3.0cm]
    \node[tbox] (T) at (0.45,0.6) {$T$};
    \draw[strand] (0.2,1.0) .. controls (0.2,1.45) and (-0.4,1.45) .. (-0.4,0.6) .. controls (-0.4,-0.25) and (0.2,-0.25) .. (0.2,0.2);
    \draw[strand] (0.7,1.0) .. controls (0.7,1.45) and (1.3,1.45) .. (1.3,0.6) .. controls (1.3,-0.25) and (0.7,-0.25) .. (0.7,0.2);
    \node[below] at (0.45,-0.35) {$D(T)$};
  \end{scope}
\end{tikzpicture}
\caption{The identity $\mathbf{1}$ and generators $e_i, g_i, g_i^{-1}$ of $\mathcal{S}_k$ (top), and the $2$-tangle operations $T_1 \boxplus T_2$, $T_1 \boxtimes T_2$, $N(T)$, and $D(T)$ (bottom).}
\label{fig:tangles}
\end{figure}

Let $\mathcal{S}_k$ denote the \emph{$Q$-polynomial skein algebra of $(k, k)$-tangles}: the $\mathbb{Z}[x, x^{-1}]$-algebra spanned by $(k, k)$-tangle diagrams under vertical stacking, modulo planar isotopy relative to the boundary, the Reidemeister moves, the $Q$-skein relation $T_+ + T_- = x(T_0 + T_\infty)$, and $T \sqcup U = \left(\frac{2}{x} - 1\right) T$. Its identity $\mathbf{1}$ consists of $k$ vertical strands. Since $\mathcal{S}_k$ is a specialization of the Kauffman tangle algebra, which is isomorphic to the Birman--Murakami--Wenzl algebra~\cite{BirmanWenzl1989,Murakami1987,MortonWassermann2010,GoodmanHauschildMosley2009}, $\mathcal{S}_k$ is generated as a $\mathbb{Z}[x, x^{-1}]$-algebra by the positive crossings $g_i$ and horizontal smoothings $e_i$ on strands $(i, i+1)$ ($1 \le i \le k - 1$; see Figure~\ref{fig:tangles}), which satisfy $g_i + g_i^{-1} = x(\mathbf{1} + e_i)$.

For $k = 2$, we write $g := g_1$ and $e := e_1$, and denote horizontal tangle sum by $T_1 \boxplus T_2$, vertical tangle product (stacking) by $T_1 \boxtimes T_2$, and the numerator and denominator closures by $N(T)$ and $D(T)$ (Figure~\ref{fig:tangles}). Every $T \in \mathcal{S}_2$ can be written uniquely as
\[
  T = h e + v \mathbf{1} + c g
\]
with $h, v, c \in \mathbb{Z}[x, x^{-1}]$. Indeed, for uniqueness, if $T = h e + v \mathbf{1} + c g = 0$, then $Q_{N(T)} = Q_{D(T)} = Q_{N(T \boxplus g)} = 0$. This yields a homogeneous linear system in $h, v, c$ whose $3 \times 3$ coefficient matrix specializes at $x = 2$ to $\left(\begin{smallmatrix} 0 & 1 & 1 \\ 1 & 0 & 1 \\ 1 & 1 & 4 \end{smallmatrix}\right)$ with determinant $-2 \neq 0$; hence $h = v = c = 0$.

Let $\mathcal{A}_+$ be the class of $(2, 2)$-tangle diagrams generated by $g$ under $\boxplus$ and $\boxtimes$; that is, $\mathcal{A}_+$ is the smallest class of $(2, 2)$-tangle diagrams such that
\begin{enumerate}
  \item $g \in \mathcal{A}_+$;
  \item if $T_1, T_2 \in \mathcal{A}_+$, then both $T_1 \boxplus T_2 \in \mathcal{A}_+$ and $T_1 \boxtimes T_2 \in \mathcal{A}_+$.
\end{enumerate}

\begin{figure}[ht]
\centering
\begin{tikzpicture}[
  line cap=round,
  strand/.style={thick},
  box/.style={draw=black!40, densely dashed, rounded corners=4pt}
]
  \begin{scope}[xshift=0cm]
    \draw[box] (-0.22,-0.02) rectangle (2.02,2.04);
    \draw[box] (2.18,-0.02) rectangle (3.30,2.04);
    \node[black!60, font=\scriptsize, above] at (0.90,2.24) {$(g \boxplus g) \boxtimes g$};
    \node[black!60, font=\scriptsize, above] at (2.74,2.24) {$g \boxtimes g$};

    \draw[strand] (0.7,1.8) to[out=45, in=135] (1.1,1.8);
    \draw[strand] (0.7,1.2) to[out=-45, in=-135] (1.1,1.2);
    \draw[strand] (0.1,1.2) to[out=-135, in=135] (0.6,0.7);
    \draw[strand] (1.7,1.2) to[out=-45, in=45] (1.2,0.7);

    \draw[strand] (2.4,1.2) to[out=-135, in=135] (2.4,0.7);
    \draw[strand] (3.0,1.2) to[out=-45, in=45] (3.0,0.7);

    \draw[strand] (1.7,1.8) to[out=45, in=135] (2.4,1.8);
    \draw[strand] (1.2,0.1) to[out=-45, in=-135] (2.4,0.1);

    \draw[strand] (0.1,1.8) to[out=135, in=-90] (-0.05,2.22);
    \draw[strand] (3.0,1.8) to[out=45, in=-90] (3.15,2.22);
    \draw[strand] (0.6,0.1) to[out=-135, in=90] (0.45,-0.32);
    \draw[strand] (3.0,0.1) to[out=-45, in=90] (3.15,-0.32);

    \foreach \cx/\cy in {0.4/1.5, 1.4/1.5, 0.9/0.4, 2.7/1.5, 2.7/0.4} {
      \draw[strand] (\cx-0.3,\cy+0.3) -- (\cx+0.3,\cy-0.3);
      \draw[white, line width=5pt, line cap=butt] (\cx-0.14,\cy-0.14) -- (\cx+0.14,\cy+0.14);
      \draw[strand] (\cx-0.3,\cy-0.3) -- (\cx+0.3,\cy+0.3);
    }

    \node[below] at (1.55,-0.48) {$T = \bigl((g \boxplus g) \boxtimes g\bigr) \boxplus (g \boxtimes g) \in \mathcal{A}_+$};
  \end{scope}

  \begin{scope}[xshift=5.8cm]
    \draw[strand] (0.7,1.8) to[out=45, in=135] (1.1,1.8);
    \draw[strand] (0.7,1.2) to[out=-45, in=-135] (1.1,1.2);
    \draw[strand] (0.1,1.2) to[out=-135, in=135] (0.6,0.7);
    \draw[strand] (1.7,1.2) to[out=-45, in=45] (1.2,0.7);

    \draw[strand] (2.4,1.2) to[out=-135, in=135] (2.4,0.7);
    \draw[strand] (3.0,1.2) to[out=-45, in=45] (3.0,0.7);

    \draw[strand] (1.7,1.8) to[out=45, in=135] (2.4,1.8);
    \draw[strand] (1.2,0.1) to[out=-45, in=-135] (2.4,0.1);

    \draw[strand] (0.1,1.8) to[out=135, in=45, looseness=0.72] (3.0,1.8);
    \draw[strand] (0.6,0.1) to[out=-135, in=-45, looseness=0.78] (3.0,0.1);

    \foreach \cx/\cy in {0.4/1.5, 1.4/1.5, 0.9/0.4, 2.7/1.5, 2.7/0.4} {
      \draw[strand] (\cx-0.3,\cy+0.3) -- (\cx+0.3,\cy-0.3);
      \draw[white, line width=5pt, line cap=butt] (\cx-0.14,\cy-0.14) -- (\cx+0.14,\cy+0.14);
      \draw[strand] (\cx-0.3,\cy-0.3) -- (\cx+0.3,\cy+0.3);
    }

    \node[below] at (1.55,-0.48) {$N(T)$};
  \end{scope}
\end{tikzpicture}
\caption{A tangle $T \in \mathcal{A}_+$ built from $g$ via $\boxplus$ and $\boxtimes$ (left) and the resulting alternating arborescent diagram $N(T)$ (right).}
\label{fig:arborescent-example}
\end{figure}
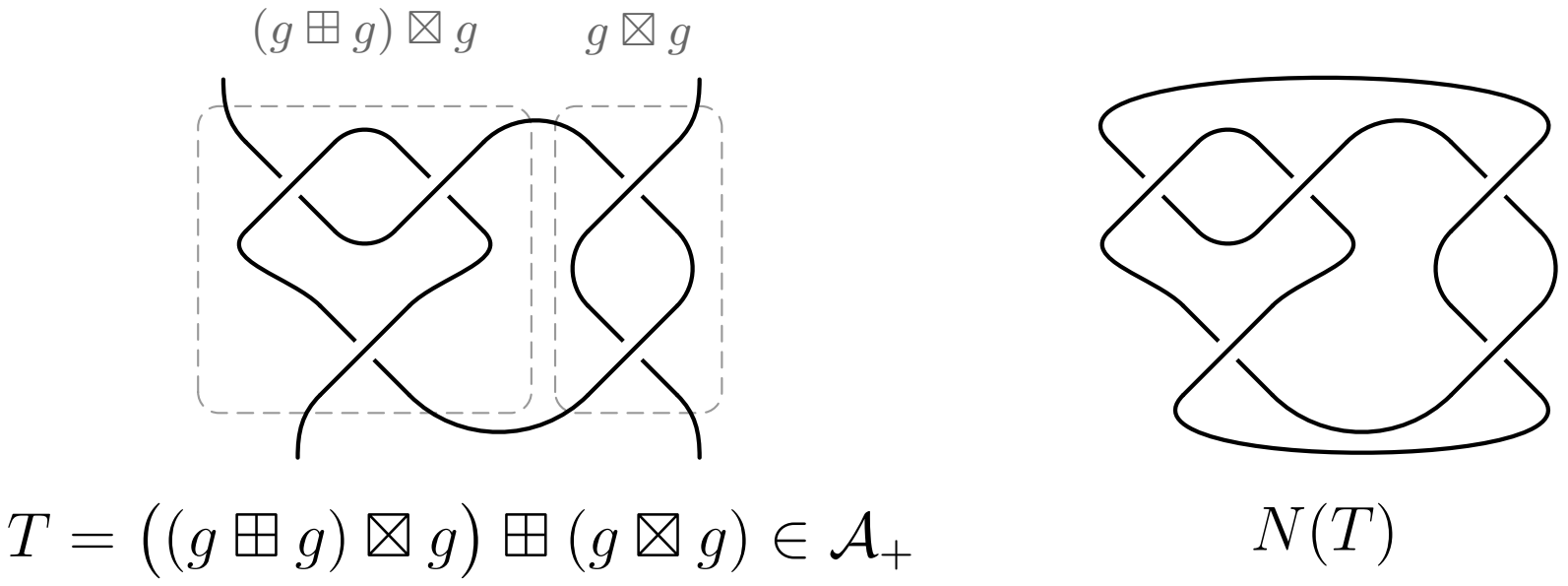

Figure~\ref{fig:arborescent-example} illustrates an example of a tangle $T \in \mathcal{A}_+$ built from $g$ via $\boxplus$ and $\boxtimes$, together with its numerator closure $N(T)$, which is an alternating arborescent diagram.

\newpage
\subsection{Proof of Theorem~\ref{thm:uniform-boundedness} and Corollary~\ref{cor:alt-montesinos}}

\begin{lemma}[Invariant Region]\label{lem:invariant-region}
Let $x \in \CC$ satisfy $|x| \ge 14$. For every $T = h e + v \mathbf{1} + c g \in \mathcal{A}_+$, we have
\begin{equation}\label{eq:inv-general}
  c \neq 0, \qquad \left|\frac{h}{c}\right| + \left|\frac{v}{c}\right| \le 2.
\end{equation}
Moreover, for any $T_1, T_2 \in \mathcal{A}_+$, the stronger bounds
\begin{equation}\label{eq:inv-sum}
  \left|\frac{h}{c}\right| + \left|\frac{v}{c} - 1\right| \le \frac{67}{70} < 1 \quad (T = T_1 \boxplus T_2),
  \qquad
  \left|\frac{v}{c}\right| + \left|\frac{h}{c} - 1\right| \le \frac{67}{70} < 1 \quad (T = T_1 \boxtimes T_2)
\end{equation}
hold.
\end{lemma}

\begin{proof}
We proceed by structural induction on $T \in \mathcal{A}_+$. For $T = g$, we have $(h, v, c) = (0, 0, 1)$, so \eqref{eq:inv-general} holds trivially.

\emph{Case $T = T_1 \boxplus T_2$.} Write $T_i = h_i e + v_i \mathbf{1} + c_i g$. By the induction hypothesis, $c_i \neq 0$ and $\alpha_i := h_i/c_i$, $\beta_i := v_i/c_i$ satisfy $|\alpha_i| + |\beta_i| \le 2$. From the skein relation $(g \boxplus g) + e = x(g + \mathbf{1})$, horizontal tangle sum acts on the basis by
\begin{align*}
  e \boxplus e &= e, & e \boxplus \mathbf{1} &= \mathbf{1} \boxplus e = \mathbf{1}, & \mathbf{1} \boxplus \mathbf{1} &= \left(\frac{2}{x} - 1\right) \mathbf{1}, \\
  e \boxplus g &= g \boxplus e = g, & \mathbf{1} \boxplus g &= g \boxplus \mathbf{1} = \mathbf{1}, & g \boxplus g &= -e + x \mathbf{1} + x g.
\end{align*}
Expanding $T_1 \boxplus T_2 = h e + v \mathbf{1} + c g$ gives
\begin{align*}
  h &= c_1 c_2 (\alpha_1 \alpha_2 - 1), \qquad c = c_1 c_2 (x + \alpha_1 + \alpha_2), \\
  v &= c_1 c_2 \left(x + \alpha_1 \beta_2 + \beta_1 \alpha_2 + \left(\frac{2}{x} - 1\right)\beta_1 \beta_2 + \beta_1 + \beta_2\right).
\end{align*}
Since $|x| \ge 14$ and $|\alpha_1| + |\alpha_2| \le 4$, we have $|x + \alpha_1 + \alpha_2| \ge 10$, so $c \neq 0$. Subtracting $c$ from $v$ cancels the $c_1 c_2 x$ term; using $\left|\frac{2}{x} - 1\right| \le 1 + \frac{2}{|x|}$ and $|\beta_1||\beta_2| \le 4$, the triangle inequality gives
\begin{align*}
  \left|\frac{h}{c}\right| + \left|\frac{v}{c} - 1\right|
  &\le \frac{1 + (|\alpha_1| + |\beta_1|)(|\alpha_2| + |\beta_2|) + \frac{2}{|x|}|\beta_1||\beta_2| + (|\alpha_1| + |\beta_1|) + (|\alpha_2| + |\beta_2|)}{10} \\
  &\le \frac{1 + 4 + \frac{2}{14} \cdot 4 + 4}{10} = \frac{67}{70} < 1,
\end{align*}
which is the first bound in \eqref{eq:inv-sum}. Consequently, $\left|\frac{h}{c}\right| + \left|\frac{v}{c}\right| \le 1 + \left|\frac{h}{c}\right| + \left|\frac{v}{c} - 1\right| \le 1 + \frac{67}{70} < 2$, establishing \eqref{eq:inv-general}.

\emph{Case $T = T_1 \boxtimes T_2$.} Reflection across the diagonal preserves the defining relations of $\mathcal{S}_2$ and hence induces a linear involution $\tau$ of $\mathcal{S}_2$ satisfying $\tau(e) = \mathbf{1}$, $\tau(\mathbf{1}) = e$, $\tau(g) = g$, and $T_1 \boxtimes T_2 = \tau\bigl(\tau(T_1) \boxplus \tau(T_2)\bigr)$. Thus the coefficients of $T_1 \boxtimes T_2$ are obtained from those of $T_1 \boxplus T_2$ by swapping $(h_i, v_i)$ and $(h, v)$. By symmetry of \eqref{eq:inv-general}, the preceding estimate yields $c \neq 0$, the second bound in \eqref{eq:inv-sum}, and \eqref{eq:inv-general}.
\end{proof}

\begin{reptheorem}{thm:uniform-boundedness}[Uniform Boundedness]
If a link $L$ admits an alternating arborescent diagram, then all roots of $Q_L(x)$ satisfy $|x| < 14$.
\end{reptheorem}

\begin{proof}
The bound holds for the unknot since $Q_U(x) = 1$, and is preserved under split unions since $Q_{L_1 \sqcup L_2} = \left(\frac{2}{x} - 1\right) Q_{L_1} Q_{L_2}$. Let $D$ be an alternating arborescent diagram obtained from a tangle with at least one crossing. By induction on its construction, each alternating tangle has the same over-under pattern at its four endpoints as either $g$ or $g^{-1}$. At each horizontal sum or vertical product, alternation along the joining strands forces the patterns of the two tangles to agree. Thus all single crossings in the construction of $D$ have the same type. A denominator closure can be changed into a numerator closure by the diagonal reflection $\tau$. By mirror-image invariance $Q_{\overline{L}} = Q_L$, we may assume $D = N(T)$ for some $T \in \mathcal{A}_+$.

We prove the bound by induction on the number of crossings of $T$. If $T = g$, then $N(T) = U$. If the last operation is a vertical product $T = T_1 \boxtimes T_2$, then $N(T) = N(T_1) \# N(T_2)$. Both $N(T_1)$ and $N(T_2)$ are alternating arborescent diagrams with fewer crossings, since their closing arcs join an overpassing strand to an underpassing strand. By the induction hypothesis and $Q_{L_1 \# L_2} = Q_{L_1} Q_{L_2}$, the bound also holds for $N(T)$. Thus it remains to consider $T = T_1 \boxplus T_2$ with $T_1, T_2 \in \mathcal{A}_+$.

Let $|x| \ge 14$. Since $N(e) = U \sqcup U$ and $N(\mathbf{1}) = N(g) = U$, writing $T = h e + v \mathbf{1} + c g$ gives
\[
  Q_D(x) = \left(\frac{2}{x} - 1\right) h + v + c = c \left( 2 + \left(\frac{2}{x} - 1\right)\frac{h}{c} + \left(\frac{v}{c} - 1\right) \right).
\]
By Lemma~\ref{lem:invariant-region} and $\left|\frac{2}{x} - 1\right| \le \frac{8}{7}$, we have $c \neq 0$ and
\[
  \left|\left(\frac{2}{x} - 1\right)\frac{h}{c} + \left(\frac{v}{c} - 1\right)\right|
  \le \frac{8}{7}\left(\left|\frac{h}{c}\right| + \left|\frac{v}{c} - 1\right|\right)
  \le \frac{8}{7} \cdot \frac{67}{70} = \frac{268}{245} < 2,
\]
whence $Q_D(x) \neq 0$.
\end{proof}

\begin{remark}
Our main aim is to establish the existence of a uniform bound. For $|x|\ge R>4$, the estimate in Lemma~\ref{lem:invariant-region} gives $(9+8/R)/(R-4)$, which is at most $1$ for $R\ge (13+\sqrt{201})/2\approx 13.589$. We choose $14$ for simplicity.
\end{remark}

\begin{repcorollary}{cor:alt-montesinos}[Alternating Montesinos Links]
If $L$ is an alternating Montesinos link, then all roots of $Q_L(x)$ satisfy $|x| < 14$.
\end{repcorollary}

\begin{proof}
Let $L$ be an alternating Montesinos link. If $L$ has at most two non-integer rational tangles, then $L$ is a $2$-bridge link and admits an alternating rational (in particular, alternating arborescent) diagram.

Assume now that $L$ has at least three non-integer rational tangles. Then $L$ admits a prime reduced Montesinos diagram $D$ in the sense of Lickorish and Thistlethwaite~\cite{LickorishThistlethwaite1988}. By~\cite[Theorem~10]{LickorishThistlethwaite1988}, $D$ realizes the minimal crossing number of $L$, so $c(D) = c(L)$. Since $L$ is alternating, a theorem of Kauffman~\cite{Kauffman1987}, Murasugi~\cite{Murasugi1987}, and Thistlethwaite~\cite{Thistlethwaite1987} yields $\operatorname{span} V_L(t) = c(L)$, where $V_L(t)$ denotes the Jones polynomial of $L$. On the other hand, if the prime diagram $D$ were non-alternating, the same result would imply $\operatorname{span} V_L(t) < c(D) = c(L)$, a contradiction. Thus $D$ must be alternating.

In either case, $L$ admits an alternating Montesinos diagram, which is in particular an alternating arborescent diagram. The result therefore follows from Theorem~\ref{thm:uniform-boundedness}.
\end{proof}

\subsection{Proof of Theorem~\ref{thm:pretzel-unbounded}}

\begin{reptheorem}{thm:pretzel-unbounded}[Unbounded Roots for Non-Alternating Arborescent Links]
For the non-alternating pretzel links $L_n := P(4, -3, \dots, 4, -3)$ ($n$ pairs, $n \ge 2$), the $Q$-polynomial $Q_{L_n}(x)$ has roots $x_n$ satisfying
\[
  x_n = \sqrt{\frac{n}{\pi}}\, e^{\pm i\pi/4} + o(\sqrt{n}) \qquad (n \to \infty).
\]
In particular, the roots of $Q_{L_n}(x)$ are unbounded.
\end{reptheorem}

\begin{proof}
For $n \ge 2$, the standard diagram of $L_n$ is a prime, reduced, non-alternating Montesinos diagram. Hence $L_n$ is non-alternating by the same argument as in the proof of Corollary~\ref{cor:alt-montesinos}.

Let $g^{-1} = x(\mathbf{1} + e) - g$ be a single negative crossing, and set $B := g^{\boxtimes 4} \boxplus (g^{-1})^{\boxtimes 3}$, so that $L_n = N(B^{\boxplus n})$. Using $g^{\boxtimes 2} = x e - \mathbf{1} + x g$, $(g^{-1})^{\boxtimes 2} = x e - \mathbf{1} + x g^{-1}$, and $g \boxtimes e = g^{-1} \boxtimes e = e$, we obtain
\[
  g^{\boxtimes 4} = (x^3 + x^2)e + (1 - x^2)\mathbf{1} + (x^3 - 2x)g,
  \qquad
  (g^{-1})^{\boxtimes 3} = (x^3 + x^2)e + (x^3 - 2x)\mathbf{1} + (1 - x^2)g.
\]
Computing their horizontal sum using the multiplication rules for $\boxplus$ in the proof of Lemma~\ref{lem:invariant-region} gives $B = h_b e + v_b \mathbf{1} + c_b g$ with
\begin{align*}
  h_b &= x^6 + 3x^5 + x^4 - 3x^3 + 2x, \\
  v_b &= x^6 + x^5 - 5x^4 - 4x^3 + 7x^2 + 2x - 3, \\
  c_b &= -x^3 - x^2.
\end{align*}

In the basis $(e, \mathbf{1}, g)$, right horizontal sum $T \mapsto T \boxplus B$ is represented by
\[
  M_B = \begin{pmatrix}
    h_b & 0 & -c_b \\
    v_b & \lambda_v & v_b + x c_b \\
    c_b & 0 & h_b + x c_b
  \end{pmatrix},
  \qquad \lambda_v := h_b + \left(\frac{2}{x} - 1\right)v_b + c_b.
\]
The eigenvalues of $M_B$ are
\[
  \lambda_\pm = h_b + c_b\,\frac{x \pm \sqrt{x^2 - 4}}{2}, \qquad \lambda_v.
\]
Since $e$ is the identity for $\boxplus$, the coordinate vector of $B^{\boxplus n} = e \boxplus B^{\boxplus n}$ is $M_B^n (1, 0, 0)^T$. Diagonalizing $M_B$ and taking the numerator closure $N(B^{\boxplus n})$ gives
\[
  Q_{L_n}(x) = A(x)\bigl(\lambda_+^n + \lambda_-^n\bigr) + A_v(x)\,\lambda_v^n,
\]
where
\[
  A(x) = \frac{2(x - 1)}{x(x - 2)}, \qquad A_v(x) = -\frac{x}{x - 2}.
\]

On $|x| > 2$, taking the principal branch $\sqrt{x^2 - 4} = x\sqrt{1 - 4/x^2}$ makes $\lambda_\pm(x)$ holomorphic, and as $|x| \to \infty$ we have $\lambda_-(x) = x^6 + O(x^5)$, $c_b\sqrt{x^2 - 4} = -x^4 + O(x^3)$, and $\lambda_v(x) = 4x^5 + O(x^4)$, so
\[
  \frac{\lambda_+(x)}{\lambda_-(x)} = 1 + \frac{c_b\sqrt{x^2 - 4}}{\lambda_-(x)} = 1 - \frac{1}{x^2} + O(x^{-3}),
  \qquad \frac{\lambda_v(x)}{\lambda_-(x)} = O(x^{-1}),
  \qquad \frac{A_v(x)}{A(x)} = O(x).
\]
Let $K \subset \CC \setminus \{0\}$ be any compact subset, so that $0 < r \le |w| \le R$ on $K$ for some constants $r, R$. Setting $x = \sqrt{n}\, w$, we have $r\sqrt{n} \le |x| \le R\sqrt{n}$ on $K$, so $|x| \to \infty$ uniformly on $K$ as $n \to \infty$. In particular, for sufficiently large $n$ the functions $A(\sqrt{n}\, w)$ and $\lambda_-(\sqrt{n}\, w)$ are nonvanishing and holomorphic in a neighbourhood of $K$, and there exist constants $C_1, C_2 > 0$ (depending only on $K$) such that
\[
  \frac{\lambda_+(\sqrt{n}\, w)}{\lambda_-(\sqrt{n}\, w)} = 1 - \frac{1}{n w^2} + O(n^{-3/2}),
  \qquad
  \left|\frac{A_v(\sqrt{n}\, w)}{A(\sqrt{n}\, w)}\left(\frac{\lambda_v(\sqrt{n}\, w)}{\lambda_-(\sqrt{n}\, w)}\right)^n\right|
  \le C_1\sqrt{n}\left(\frac{C_2}{\sqrt{n}}\right)^n
\]
uniformly for $w \in K$. Since $\log(1 + u) = u + O(u^2)$ as $u \to 0$, we have uniformly on $K$:
\begin{align*}
  \left(1 - \frac{1}{n w^2} + O(n^{-3/2})\right)^n
  &= \exp\!\left(n\log\left(1 - \frac{1}{n w^2} + O(n^{-3/2})\right)\right) \\
  &= \exp\!\left(n\left(-\frac{1}{n w^2} + O(n^{-3/2}) + O(n^{-2})\right)\right) \\
  &= \exp\!\left(-\frac{1}{w^2} + O(n^{-1/2})\right)
  \longrightarrow e^{-1/w^2}
\end{align*}
as $n \to \infty$. Hence, uniformly on $K$,
\[
  \frac{Q_{L_n}(\sqrt{n}\, w)}{A(\sqrt{n}\, w)\,\lambda_-(\sqrt{n}\, w)^n}
  = 1 + \left(1 - \frac{1}{n w^2} + O(n^{-3/2})\right)^n + o(1)
  \longrightarrow 1 + e^{-1/w^2}.
\]
Since the nonconstant limit $1 + e^{-1/w^2}$ has simple zeros at $w_0 = \frac{e^{\pm i\pi/4}}{\sqrt{\pi}}$, Hurwitz's theorem yields zeros $w_n$ of $Q_{L_n}(\sqrt{n}\, w)$ satisfying $w_n \to w_0$ as $n \to \infty$, giving roots $x_n = \sqrt{n}\, w_n = \sqrt{\frac{n}{\pi}}\, e^{\pm i\pi/4} + o(\sqrt{n})$ of $Q_{L_n}(x)$.
Since $L_n$ is a Montesinos link and $|x_n|\to\infty$, Corollary~\ref{cor:alt-montesinos} also implies that $L_n$ is non-alternating for all sufficiently large $n$.
\end{proof}

\subsection{Proof of Theorem~\ref{thm:weaving-unbounded}}

\begin{reptheorem}{thm:weaving-unbounded}[Unbounded Roots for Alternating, Non-Arborescent Links]
For the alternating weaving links $W(3, n) := \widehat{(\sigma_1 \sigma_2^{-1})^n}$ ($n \ge 4$), the $Q$-polynomial $Q_{W(3, n)}(x)$ has roots $x_n$ satisfying
\[
  x_n = -\frac{i}{\pi}\, n + o(n) \qquad (n \to \infty).
\]
In particular, the roots of $Q_{W(3, n)}(x)$ are unbounded.
\end{reptheorem}

\begin{proof}
Working in $\mathcal{S}_3$ over $\CC(x)$, set $B := g_1 g_2^{-1}$, so that $W(3, n) = \widehat{B^n}$, and let $J := \mathcal{S}_3 e_1 \mathcal{S}_3 + \mathcal{S}_3 e_2 \mathcal{S}_3$ be the two-sided ideal generated by $e_1, e_2$. To obtain a linear recurrence for $Q_n := Q_{W(3, n)}(x)$, we find an annihilating polynomial $q(t)p(t)$ such that $q(B)p(B) = 0$ by showing $p(B) \in J$ and $q(B)J = 0$.

\emph{Step 1: $p(B) \in J$.} Modulo $J$, we have $g_i^2 \equiv x g_i - \mathbf{1}$ and $g_i^{-1} \equiv x\mathbf{1} - g_i$. Thus $B \equiv g_1(x\mathbf{1} - g_2) = x g_1 - g_1 g_2$, and multiplying on the right by $g_1$ gives $B g_1 \equiv x^2 g_1 - x\mathbf{1} - g_1 g_2 g_1$. Multiplying again by $g_2^{-1}$ and using $g_1 g_2 g_1 = g_2 g_1 g_2$, we obtain
\begin{align*}
  B^2 = B g_1 g_2^{-1}
  &\equiv x^2 B - x(x\mathbf{1} - g_2) - g_2 g_1 \\
  &= x^2 B - x^2\mathbf{1} + g_2(x\mathbf{1} - g_1)
  \equiv x^2 B - x^2\mathbf{1} + B^{-1} \pmod{J}.
\end{align*}
Hence
\[
  p(B) := B^3 - x^2 B^2 + x^2 B - \mathbf{1} = (B - \mathbf{1})\bigl(B^2 - (x^2 - 1)B + \mathbf{1}\bigr) \in J.
\]

\emph{Step 2: $q(B)J = 0$.} Let $V_1 := \operatorname{span}\{u_1, u_2, u_3\}$ with $u_1 = e_1$, $u_2 = e_2 e_1$, and $u_3 = g_2^{-1} e_1 = g_1 e_2 e_1$. Using $g_i e_i = e_i$, $e_1 e_2 e_1 = e_1$, $e_i^2 = (\frac{2}{x} - 1)e_i$, $g_i^2 = x g_i - \mathbf{1} + x e_i$, and $g_i^{-2} = x g_i^{-1} - \mathbf{1} + x e_i$, direct calculation shows that $V_1$ is closed under left multiplication by $g_1, g_2^{-1}, e_1, e_2$ (hence $\mathcal{S}_3 e_1 \subseteq V_1$), and that $B = g_1 g_2^{-1}$ acts on $V_1$ by
\[
  B u_1 = x u_1 - u_2 + x u_3, \qquad B u_2 = u_3, \qquad B u_3 = (x^2 - 1)u_1 - x u_2 + (x^2 + x)u_3.
\]
The characteristic polynomial of this $3 \times 3$ matrix is
\[
  q(t) := t^3 - (x^2 + 2x)t^2 + (x^2 + 2x)t - 1 = (t - 1)\bigl(t^2 - (x^2 + 2x - 1)t + 1\bigr),
\]
so $q(B)V_1 = 0$ by the Cayley--Hamilton theorem. Reflection in a vertical line sends $V_1$ to the left ideal $V_2 := \operatorname{span}\{e_2, e_1 e_2, g_1 e_2\}$ and $B$ to $g_2^{-1}g_1 = g_1^{-1}Bg_1$. Thus $\mathcal{S}_3 e_2 \subseteq V_2$ and $q(g_1^{-1}Bg_1)V_2 = 0$. Since $g_1 V_2 = V_2$, we obtain $q(B)V_2 = 0$. Since $J \subseteq V_1 \mathcal{S}_3 + V_2 \mathcal{S}_3$, it follows that $q(B)J = 0$, and therefore $q(B)p(B) = 0$.

\emph{Step 3: Closed form and asymptotics.} Multiplying $q(B)p(B) = 0$ by $B^n$ and taking the braid closure shows that $Q_n$ satisfies the linear recurrence with characteristic polynomial $q(t)p(t) = 0$. Let $\lambda_2^{\pm 1}$ and $\lambda_3^{\pm 1}$ be the roots of $t^2 - (x^2 - 1)t + 1 = 0$ and $t^2 - (x^2 + 2x - 1)t + 1 = 0$, respectively, chosen so that $|\lambda_2|, |\lambda_3| \sim |x|^2$ as $|x| \to \infty$. Since $B^{-1} = g_2(g_1^{-1} g_2)g_2^{-1}$, the closure $W(3, -n) = \widehat{B^{-n}} = \widehat{(g_1^{-1} g_2)^n}$ is the mirror image of $W(3, n)$, so $Q_{-n} = Q_n$ for all $n \in \ZZ$. This symmetry eliminates the linear $n$-term from the double root $t = 1$ and equates the coefficients of $\lambda_j^n$ and $\lambda_j^{-n}$, giving
\[
  Q_n(x) = c_0(x) + c_2(x)\bigl(\lambda_2^n + \lambda_2^{-n}\bigr) + c_3(x)\bigl(\lambda_3^n + \lambda_3^{-n}\bigr).
\]
Substituting the initial values $Q_0 = (\frac{2}{x} - 1)^2$ ($U \sqcup U \sqcup U$), $Q_1 = 1$ ($U$), and $Q_2 = 2x^3 + 4x^2 - 2x - 3$ (the figure-eight knot $4_1$) and solving the $3 \times 3$ linear system yields
\[
  c_0(x) = \frac{x^4 + x^2 + 4x - 4}{x^2(x^2 - 3)}, \qquad
  c_2(x) = -\frac{(x - 1)^2(x + 2)^2}{x^2(x^2 - 3)}, \qquad
  c_3(x) = 1.
\]

As $|x| \to \infty$, we have $\lambda_2(x) = x^2 - 1 + O(x^{-2})$ and $\lambda_3(x) = x^2 + 2x - 1 + O(x^{-2})$, so
\[
  \frac{\lambda_3(x)}{\lambda_2(x)} = 1 + \frac{2}{x} + O(x^{-3}), \qquad c_2(x) = -1 + O(x^{-1}), \qquad c_0(x) = O(1).
\]
Let $K \subset \CC \setminus \{0\}$ be any compact subset, so that $0 < r \le |w| \le R$ on $K$ for some constants $r, R$. Setting $x = n w$, we have $r n \le |x| \le R n$ on $K$, so $|x| \to \infty$ uniformly on $K$ as $n \to \infty$. In particular, for sufficiently large $n$ the branches $\lambda_2(n w)$ and $\lambda_3(n w)$ are nonvanishing and holomorphic in a neighbourhood of $K$, and there exists a constant $C > 0$ (depending only on $K$) such that $|\lambda_2(n w)|^{-1} \le C n^{-2}$ and $|\lambda_3(n w)|^{-1} \le C n^{-2}$ on $K$. Using $\log(1 + u) = u + O(u^2)$ again, we obtain uniformly on $K$:
\begin{align*}
  \left(1 + \frac{2}{n w} + O(n^{-3})\right)^n
  &= \exp\!\left(n\log\left(1 + \frac{2}{n w} + O(n^{-3})\right)\right) \\
  &= \exp\!\left(n\left(\frac{2}{n w} + O(n^{-3}) + O(n^{-2})\right)\right) \\
  &= \exp\!\left(\frac{2}{w} + O(n^{-1})\right)
  \longrightarrow e^{2/w}
\end{align*}
as $n \to \infty$. Hence, uniformly on $K$,
\[
  \frac{Q_{W(3, n)}(n w)}{\lambda_2(n w)^n}
  = c_2(n w) + \left(1 + \frac{2}{n w} + O(n^{-3})\right)^n + o(1)
  \longrightarrow e^{2/w} - 1.
\]
Since the nonconstant limit $e^{2/w} - 1$ has a simple zero at $w_0 = -\frac{i}{\pi}$, Hurwitz's theorem yields zeros $w_n$ of $Q_{W(3, n)}(n w)$ with $w_n \to w_0$ as $n \to \infty$, giving roots $x_n = n w_n = -\frac{i}{\pi}\, n + o(n)$ of $Q_{W(3, n)}(x)$.
\end{proof}

\begin{remark}
For $n \ge 4$, the $2$-fold branched cover of $S^3$ branched along $W(3, n)$ is the Fibonacci manifold $M_n$~\cite{VesninMednykh1996}, which is a closed hyperbolic $3$-manifold~\cite{MednykhVesnin1995,HellingKimMennicke1998}. Since the $2$-fold branched cover of any arborescent link is a graph manifold~\cite[p.~327]{FuterGueritaud2009} (and hence not hyperbolic), $W(3, n)$ is non-arborescent for all $n \ge 4$.
\end{remark}

\section*{Acknowledgements}

The author thanks Yeonhee Jang for her thoughtful guidance and helpful discussions, and Jumpei Yasuda for helpful discussions about this work. The author used Google's Gemini 4 Neon through the Gemini app and Google Antigravity in early December 2026 for conversational exploration of possible approaches to the proofs of the main results. The author independently verified the mathematical arguments and takes full responsibility for the contents of this paper. This work was supported by JST SPRING, Grant Number JPMJSP2139.

\bibliographystyle{plain}
\bibliography{sanko}

\begin{thebibliography}{10}

\bibitem{BirmanWenzl1989}
Joan~S. Birman and Hans Wenzl.
\newblock Braids, link polynomials and a new algebra.
\newblock {\em Trans. Amer. Math. Soc.}, 313(1):249--273, 1989.

\bibitem{MR837528}
Robert~D. Brandt, W.~B.~R. Lickorish, and Kenneth~C. Millett.
\newblock A polynomial invariant for unoriented knots and links.
\newblock {\em Invent. Math.}, 84(3):563--573, 1986.

\bibitem{FuterGueritaud2009}
David Futer and Fran{\c c}ois Gu{\'e}ritaud.
\newblock Angled decompositions of arborescent link complements.
\newblock {\em Proc. London Math. Soc. (3)}, 98(2):325--364, 2009.

\bibitem{GoodmanHauschildMosley2009}
Frederick~M. Goodman and Holly~Hauschild Mosley.
\newblock Cyclotomic {Birman--Wenzl--Murakami} algebras, {I}: Freeness and
  realization as tangle algebras.
\newblock {\em J. Knot Theory Ramifications}, 18(8):1089--1127, 2009.

\bibitem{HellingKimMennicke1998}
Heinz Helling, Ann~Chi Kim, and Jens~L. Mennicke.
\newblock A geometric study of {Fibonacci} groups.
\newblock {\em J. Lie Theory}, 8(1):1--23, 1998.

\bibitem{HirasawaMurasugi2013}
Mikami Hirasawa and Kunio Murasugi.
\newblock Various stabilities of the {Alexander} polynomials of knots and
  links.
\newblock arXiv:1307.1578, 2013.

\bibitem{Ho1985}
C.~F. Ho.
\newblock A polynomial invariant for knots and links---preliminary report.
\newblock {\em Abstracts Amer. Math. Soc.}, 6(4):300, 1985.
\newblock Abstract 821-57-16.

\bibitem{JinZhangDongTay2010}
Xian'an Jin, Fuji Zhang, Fengming Dong, and Eng~Guan Tay.
\newblock Zeros of the {Jones} polynomial are dense in the complex plane.
\newblock {\em Electron. J. Combin.}, 17(1):\#R94, 2010.

\bibitem{Kauffman1987}
Louis~H. Kauffman.
\newblock State models and the {Jones} polynomial.
\newblock {\em Topology}, 26(3):395--407, 1987.

\bibitem{KoseleffPecker2015}
Pierre-Vincent Koseleff and Daniel Pecker.
\newblock On {Alexander--Conway} polynomials of two-bridge links.
\newblock {\em J. Symbolic Comput.}, 68:215--229, 2015.

\bibitem{LickorishThistlethwaite1988}
W.~B.~R. Lickorish and Morwen~B. Thistlethwaite.
\newblock Some links with non-trivial polynomials and their crossing-numbers.
\newblock {\em Comment. Math. Helv.}, 63(4):527--539, 1988.

\bibitem{LyubichMurasugi2012}
Lilya Lyubich and Kunio Murasugi.
\newblock On zeros of the {Alexander} polynomial of an alternating knot.
\newblock {\em Topology Appl.}, 159(1):290--303, 2012.

\bibitem{MortonWassermann2010}
Hugh~R. Morton.
\newblock A basis for the {Birman--Wenzl} algebra.
\newblock arXiv:1012.3116, 2010.

\bibitem{Murakami1987}
Jun Murakami.
\newblock The {Kauffman} polynomial of links and representation theory.
\newblock {\em Osaka J. Math.}, 24(4):745--758, 1987.

\bibitem{Murasugi1987}
Kunio Murasugi.
\newblock {Jones} polynomials and classical conjectures in knot theory.
\newblock {\em Topology}, 26(2):187--194, 1987.

\bibitem{Thistlethwaite1987}
Morwen~B. Thistlethwaite.
\newblock A spanning tree expansion of the {Jones} polynomial.
\newblock {\em Topology}, 26(3):297--309, 1987.

\bibitem{Thistlethwaite1991}
Morwen~B. Thistlethwaite.
\newblock On the algebraic part of an alternating link.
\newblock {\em Pacific J. Math.}, 151(2):317--333, 1991.

\bibitem{MednykhVesnin1995}
A.~Yu. Vesnin and A.~D. Mednykh.
\newblock Hyperbolic volumes of {Fibonacci} manifolds.
\newblock {\em Siberian Math. J.}, 36(2):235--245, 1995.

\bibitem{VesninMednykh1996}
A.~Yu. Vesnin and A.~D. Mednykh.
\newblock {Fibonacci} manifolds as two-fold coverings of the three-dimensional
  sphere and the {Meyerhoff--Neumann} conjecture.
\newblock {\em Siberian Math. J.}, 37(3):461--467, 1996.

\end{thebibliography}

\end{document}